\documentclass[11pt,reqno]{amsart}
\usepackage[T1]{fontenc}
\usepackage[utf8]{inputenc}
\usepackage{lmodern,microtype}
\usepackage{amsmath,amssymb,amsthm,mathtools}
\usepackage[margin=31mm]{geometry}
\usepackage[colorlinks=true,linkcolor=blue!50!black,citecolor=blue!50!black,urlcolor=blue!50!black]{hyperref}
\usepackage{xcolor}
\usepackage{enumitem}
\setlist[enumerate]{leftmargin=*,itemsep=2pt,topsep=2pt}
\allowdisplaybreaks[2]
\title[Simultaneous weak genericity]
{Simultaneous weak genericity from escaping functions}

\author{Patrizio Cintioli}
\address{Mathematics Division, School of Science and Technology,
University of Camerino, 62032 Camerino, Italy}
\email{patrizio.cintioli@unicam.it}
\urladdr{https://patrizio-cintioli.github.io/}


\newtheorem{theorem}{Theorem}[section]
\newtheorem{lemma}[theorem]{Lemma}
\newtheorem{corollary}[theorem]{Corollary}

\theoremstyle{definition}

\theoremstyle{remark}

\newcommand{\I}{\mathcal I}
\newcommand{\om}{\omega}
\newcommand{\rest}{\upharpoonright}

\begin{document}

\begin{abstract}
A single total Turing functional $\Gamma$ is
constructed such that, for every c.e. set $A$
and every $A$-escaping function $f$, the real
$\Gamma^f$ is weakly $A$-generic. Thus the
same output works simultaneously for every
c.e. oracle relative to which $f$ is escaping.

Consequently, for every Turing ideal $\I$
with an internally cofinal family of c.e. sets,
every $\I$-escaping function computes a weakly
$\I$-generic real, without any assistance
from the ideal.

In particular, an affirmative answer is given
to a question raised by Bienvenu, Greenberg,
Patey, and Turetsky immediately after the proof
of their Proposition~7.1: the lowness assumptions
on the generating c.e. chain can be removed.
The uniformity requirement on that chain
can also be eliminated.

The proof refines a distinguished-string
construction of Andrews, Gerdes, and Miller
by using an oracle-local bound on the lengths
of competing strings, rather than deciding
their eventual stability.
\end{abstract}

\maketitle

\section{Introduction}

A \emph{Turing ideal} is a nonempty collection
$\I\subseteq\om^\om$ closed downward under Turing
reducibility and under finite Turing joins. Thus,
if $X\in\I$ and $Y\leq_T X$, then $Y\in\I$;
and if $X,Y\in\I$, then $X\oplus Y\in\I$.
We identify subsets of $\om$ with their characteristic
functions.
Let $\I$ be a Turing ideal, and call a function $f\in\om^\om$ \emph{$\I$-escaping} if no total function in $\I$ eventually dominates $f$.  A sequence $G\in2^\om$ is \emph{weakly $\I$-generic} if it meets every dense set of binary strings c.e. relative to some element of $\I$.  By $G\leq_\I f$ we mean $G\leq_T f\oplus Z$ for some $Z\in\I$.

Bienvenu, Greenberg, Patey, and
Turetsky~\cite{BGPT} ask which countable Turing
ideals have the property that every
$\I$-escaping function $\I$-computes a weakly
$\I$-generic set.

Their Proposition~7.1 is an existence result:
it asserts that there is a countable Turing ideal
$\I\models\mathsf{HI}$ such that every
$\I$-escaping function computes a weakly
$\I$-generic set, without any assistance from
$\I$. 

Here $\I\models\mathsf{HI}$ means that $\I$
satisfies the \emph{hyperimmune principle}:
for every $X\in\I$, there is an $X$-escaping
function belonging to $\I$.

The statement of that proposition does not
involve lowness. However, its proof constructs
the ideal from a strictly increasing sequence
of uniformly c.e. and uniformly low sets.
Immediately after the proof, the authors leave
open whether the lowness requirements can be
removed.

The question is answered affirmatively, and
a stronger result is obtained. The argument
does not rely on a low or uniformly presented
generating chain. Instead, it establishes a
universal conversion theorem which applies
to every Turing ideal with an internally
cofinal family of c.e. sets.

\begin{theorem}[Universal simultaneous conversion]\label{thm:simultaneous}
There is a single total Turing functional $\Gamma:\om^\om\to 2^\om$ such that, for every c.e. set $A$ and every total function $f$,
\[
 f\text{ is $A$-escaping}\quad\Longrightarrow\quad
 \Gamma^f\text{ is weakly $A$-generic}.
\]
The functional $\Gamma$ does not receive an index for $A$.
\end{theorem}

Here $f$ is \emph{$A$-escaping} if $f\not\leq^* h$ for every total $h\leq_T A$, where $f\leq^*h$ means $f(n)\leq h(n)$ for all sufficiently large $n$.  The order of quantifiers in Theorem~\ref{thm:simultaneous} is important: for any fixed $f$, the \emph{same} $\Gamma^f$ is weakly $A$-generic simultaneously for all c.e. sets $A$ relative to which $f$ is escaping.  We do not require $f$ to escape functions computable from \emph{all} c.e. sets.

\begin{corollary}[C.e.-cofinal ideals]\label{cor:ideal}
Suppose a Turing ideal $\I$ has an internally cofinal family of c.e. sets:
\[
 (\forall X\in\I)(\exists A\in\I)
 \bigl[A\text{ is c.e.}\ \&\ X\leq_T A\bigr].
\]
Then every $\I$-escaping function $f$ computes a weakly $\I$-generic set.  Indeed, $\Gamma^f$ from Theorem~\ref{thm:simultaneous} is weakly $\I$-generic.  No effective presentation of the cofinal family is required.
\end{corollary}

\begin{proof}
If $A$ is c.e. and belongs to $\I$, then every $A$-computable function belongs to $\I$.  Hence an $\I$-escaping $f$ is $A$-escaping, and $\Gamma^f$ is weakly $A$-generic.  For a dense set of strings $D$ c.e. relative to $X\in\I$, choose a c.e. $A\in\I$ with $X\leq_T A$.  The same $D$ is $A$-c.e., so $\Gamma^f$ meets $D$.
\end{proof}

\begin{corollary}[Removing the lowness hypothesis]\label{cor:chain}
Let $(A_n)_{n\in\om}$ be any sequence of c.e. sets with $A_n\leq_T A_{n+1}$, and set
\[
 \I=\{X:(\exists n)\ X\leq_T A_n\}.
\]
Every $\I$-escaping function computes a weakly $\I$-generic set.  Neither lowness nor
uniform enumerability of the sequence is needed; for this conclusion the degrees need not increase strictly.
\end{corollary}
\begin{proof}
The sequence $(A_n)_{n\in\om}$ is an
internally cofinal family of c.e. sets in
$\I$. Thus the conclusion follows immediately
from Corollary~\ref{cor:ideal}.
\end{proof}
Conversely, every Turing ideal with an internally
cofinal family of c.e. sets is generated by
some increasing sequence of c.e. sets: enumerate
its c.e. members as $(C_n)_{n\in\om}$ and take
$A_n=\bigoplus_{i\leq n}C_i$.
Thus the two corollaries describe the same class
of ideals, although no uniform enumeration of
the generating sequence is required.

The relationship between these results and
Proposition~7.1 of~\cite{BGPT} is worth
emphasizing. The ideal constructed in the proof
of that proposition has an internally cofinal
family of c.e. sets, namely its defining chain.
Corollary~\ref{cor:ideal} isolates this
structural property as a general sufficient
condition, without requiring the cofinal family
to be a chain or to have an effective presentation.

Corollary~\ref{cor:chain} then applies to the
same form of ideal used in the original proof,
but removes both the lowness and uniformity
requirements on the generating sequence.
Strict increase of the Turing degrees is
unnecessary for the genericity conclusion;
it is sufficient, however, to retain the
additional property $\I\models\mathsf{HI}$.
The construction is based on the distinguished-string
and last-absence-cost method in the proof of Andrews--Gerdes--Miller~\cite[Theorem 3.3]{AGM}.
In their verification, the fixed oracle controls when competing candidates cease changing.
Here we instead bound their \emph{lengths}, allowing each dense requirement to be verified using only its own oracle.
This ``locality'' is what allows us to include all c.e. oracles in a single effective list.

\section{A local conversion lemma}

We work in $2^{<\om}$.  For strings $\sigma,\tau$, write $\sigma\preceq\tau$ if $\sigma$ is an initial segment of $\tau$, and $\sigma\prec\tau$ for proper initial segment.  A set $U\subseteq2^{<\om}$ is \emph{dense} if every string has an extension in $U$.  A real $G$ \emph{meets} $U$ if some $\sigma\prec G$ belongs to $U$.

The following lemma is the main technical ingredient
of our proof. It separates the effective construction
of the output from the oracle-dependent verification
of individual requirements. Each requirement may
have its own oracle, and neither the oracles nor
their convergence moduli need to be given uniformly.
Only the approximations to the sets of strings must
be uniform. The crucial point is that a dense
requirement can be satisfied using the escaping
property relative to its own oracle, independently
of the behavior of the other requirements.

\begin{lemma}[Local conversion]\label{lem:local}
Suppose $U_j\subseteq 2^{<\om}$, $j\in\om$, have a computable uniform approximation
\[
 u(j,t,\sigma)\in\{0,1\},\qquad
 \lim_tu(j,t,\sigma)=\mathbf1_{U_j}(\sigma).
\]
For each $j$ suppose an oracle $B_j$ computes $U_j$ and a total nondecreasing function $m_j$ satisfying
\begin{equation}\label{eq:modulus}
 t\geq m_j(L),\quad |\sigma|\leq L
 \quad\Longrightarrow\quad
 u(j,t,\sigma)=\mathbf1_{U_j}(\sigma).
\end{equation}
Then there is a total Turing functional $\Psi:\om^\om\to 2^\om$, depending only on $u$, such that for every $j$ and $f$,
\[
 U_j\text{ is dense and $f$ is $B_j$-escaping}
 \quad\Longrightarrow\quad \Psi^f\text{ meets }U_j.
\]
The reductions to $B_j$ need not be uniform in $j$.
\end{lemma}

\begin{proof}
\textit{The construction.} Given $f$, let
\[
 g(n)=n+1+\max_{a\leq n}f(a),
\]
and put $g(-1)=-1$.  Thus $g\leq_T f$, $g$ is strictly increasing, and $g\geq f$ pointwise; every $B_j$-escaping assumption on $f$ passes to $g$.

At the beginning of stage $n$ we have an output string $x_n$ of length $n$, together with zero or one \emph{distinguished string} $\sigma_j$ for each $j<n$.  All these strings, including $x_n$, form a chain under extension.  Initially $x_0$ is empty, and no strings are distinguished.  Put $N=g(n)$ and perform the following steps.

\begin{enumerate}[label=\textup{(\arabic*)}]
\item \textit{Cancellation.} Remove each existing distinguished string $\sigma_j$ for which
\[
 (\exists t)\bigl[g(n-1)<t\leq N\ \&\ u(j,t,\sigma_j)=0\bigr].
\]
Removal does not cancel strings assigned to other requirements.

\item \textit{Assignment.} While some index $j\leq n$ has no distinguished string, let $J$ be the set of such indices and let $\tau$ be the longest string in the current chain (including $x_n$).  Define
\begin{align*}
 a_N(j,\sigma)&=\max\bigl(\{0\}\cup\{t\leq N:u(j,t,\sigma)=0\}\bigr),\\
 c_N(j,\sigma)&=\max\bigl\{|\sigma|,a_N(j,\sigma)\bigr\}.
\end{align*}
Choose a pair $(j,\sigma)$ of least cost among $j\in J$ and $\tau\prec\sigma$, breaking ties effectively; distinguish $\sigma$ for $j$, and continue.  No cancellations are performed inside this loop.

\item \textit{Output.} Let $x_{n+1}$ be the prefix of length $n+1$ of the longest string in the resulting chain.
\end{enumerate}

All steps are effective in $g$.  To see that the minimization terminates, for any $j\in J$ the candidate $(j,\tau0)$ has cost at most $C=\max\{|\tau|+1,N\}$.  A minimum can therefore be found by searching the finitely many strings of length at most $C$.  Note that we permit strings that currently appear \emph{outside} $U_j$; otherwise a nondense requirement could block the construction.  At most $n+1$ assignments occur, and the new requirement $n$ must be assigned.  Hence the final chain contains a proper extension of $x_n$, so step (3) is well-defined.  The chain invariant is preserved, and the $x_n$ are nested; set
\[
 G=\bigcup_nx_n=\Psi^f.
\]
This is a total $f$-computable real.  Any distinguished string that is never again cancelled is an initial segment of $G$.

\medskip
\noindent\textit{A bound for one requirement.} Fix $k$ for which $U_k$ is dense.  The following calculations use $B_k$ only, together with finite computable simulations of the construction.

For $M\in\om$, use $B_k$ to choose, for each of the finitely many strings $\tau$ of length at most $M$, an extension $\rho_\tau\succ\tau$ in $U_k$.  Put
\[
 R=\max\bigl(\{M+1\}\cup\{|\rho_\tau|:|\tau|\leq M\}\bigr),
 \qquad E_k(M)=\max\{R,m_k(R)\}.
\]
Then $E_k(M)>M$; for each $|\tau|\leq M$ there is $\rho\succ\tau$ such that
\begin{equation}\label{eq:extension}
 |\rho|\leq E_k(M),\qquad
 (\forall t\geq E_k(M))\ u(k,t,\rho)=1.
\end{equation}

For $n\geq k$ and a strictly increasing positive history $v=(g(0),\ldots,g(n-1))$ of length $n$, simulate the first $n$ stages using $v$.  Let $L$ be the maximum of $n$ and the lengths of the distinguished strings present just before stage $n$.  Define
\[
 T_0=L,\qquad T_{r+1}=E_k(T_r)\quad(0\leq r\leq n),
\]
and set
\begin{equation}\label{eq:H}
 H_k(n,v)=1+\max\bigl(\{T_{n+1},m_k(T_{n+1})\}
 \cup \{v(n-1):n>0\}\bigr).
\end{equation}
This bound is $B_k$-computable from $(n,v)$.

We claim that if $g\rest n=v$ and $g(n)\geq H_k(n,v)$, then by the end of stage $n$ the requirement $k$ has a true distinguished string which is never cancelled again.

Indeed, write $N=g(n)$.  If an old $\sigma_k$ survives cancellation, then $|\sigma_k|\leq L$, $u(k,N,\sigma_k)=1$, and $N\geq m_k(L)$.  Its membership in $U_k$ has stabilized, so it is true and will never be cancelled at a later stage.

Otherwise $k$ is unassigned after cancellation.  At the start of the assignment loop, the longest string has length at most $T_0$.  Suppose inductively that just before the $r$th assignment, while $k$ remains unassigned, the longest string has length at most $T_{r-1}$.  By~\eqref{eq:extension}, requirement $k$ offers a candidate extending this longest string with cost at most $T_r$: its length is at most $T_r$, and its last absence before time $N$ occurred before $T_r$.  Therefore the minimum-cost candidate chosen at the $r$th assignment has \emph{length at most $T_r$}, irrespective of which requirement it belongs to or whether its eventual membership is correct.  This gives the induction step.
Notice that at each assignment substep the candidate
for $k$ is chosen anew above the \emph{current}
longest string: a candidate considered at an earlier
substep may become incompatible when a different
requirement is assigned. The repeated application of
$E_k$ absorbs this change, without requiring the
candidates for any competing requirement to stabilize.

When $k$ is assigned, its distinguished string $\sigma$ has $c_N(k,\sigma)\leq T_r$.  If $\sigma\notin U_k$, then $N>m_k(T_{n+1})\geq m_k(T_r)$ and $|\sigma|\leq T_r$, so $u(k,N,\sigma)=0$.  Consequently $a_N(k,\sigma)=N>T_r$, a contradiction.  Thus $\sigma\in U_k$, and its membership has already stabilized by time $N$.  Since there are at most $n+1$ assignments, $k$ is eventually assigned during the loop, proving the claim.

\medskip

\noindent\textit{Removing the dependence on the history.}
The expression $H_k(n,g\rest n)$ need not itself be
$B_k$-computable, so we cannot apply escaping to it
directly. Fix the finite tuple $b=g\rest k$ as a
numerical parameter. For this fixed $b$, recursively
define a function $h_{k,b}\leq_T B_k$.
Set $h_{k,b}(n)=0$ for $n<k$.
For $n\geq k$, let $V_n=V_{n,k,b}$ consist of the
strictly increasing positive histories $v$ of
length $n$ with
\[
 v\rest k=b,\qquad
 v(j)<h_{k,b}(j)\quad(k\leq j<n),
\]
and set
\begin{equation}\label{eq:history}
 h_{k,b}(n)=
 \max\bigl(\{1\}\cup
 \{H_k(n,v):v\in V_n\}\bigr).
\end{equation}
The search for $V_n$ is finite: after the fixed first
$k$ coordinates, each coordinate lies in an interval
bounded by a previously determined value of
$h_{k,b}$. Each evaluation of $H_k$ terminates
because $U_k$ is dense. Hence $h_{k,b}$ is total
and $B_k$-computable for \emph{every fixed numerical
tuple} $b$; the index of this reduction may depend
on $b$. We do not assume that $B_k$ can recover
$b$ from $g$.

As $g$ is $B_k$-escaping, it cannot be eventually
dominated by the particular function
$h_{k,b}\leq_T B_k$. Thus there is an $n\geq k$
with $g(n)\geq h_{k,b}(n)$.
Choose the least such $n\geq k$.
Then $g(j)<h_{k,b}(j)$ for all $k\leq j<n$,
whence the actual history $g\rest n$ lies in $V_n$.
By~\eqref{eq:history},
\[
 g(n)\geq h_{k,b}(n)\geq H_k(n,g\rest n).
\]
By the preceding claim, requirement $k$ has a
permanent true distinguished string, hence $G$
meets $U_k$. This argument only used the
$B_k$-escaping property and did not require
anything of the other oracles.
As $k$ was arbitrary, the lemma follows.

\end{proof}

\section{Simultaneously handling all c.e. oracles}

We now apply Lemma~\ref{lem:local} to obtain
Theorem~\ref{thm:simultaneous}. The key step
is to represent the effectively open sets
relative to all c.e. oracles by a single
uniformly computable approximation satisfying
the hypotheses of the lemma. This is achieved
by replacing each oracle-c.e. set of strings
with a time-bounded representative generating
the same open set and admitting a convergence
modulus computable in the corresponding oracle.

Fix a standard effective enumeration $(A_i)_{i\in\om}$ of \emph{all} c.e. sets, with uniformly computable increasing finite approximations $(A_{i,t})_{t\in\om}$.  For any oracle $A$, let $(W_e^A)_{e\in\om}$ enumerate the sets of binary strings c.e. relative to $A$, with a standard time-bounded oracle-machine enumeration.

For every pair $(i,e)$ define the decidable-in-$A_i$ set of strings
\begin{equation}\label{eq:representatives}
 U_{i,e}=\left\{\sigma\in2^{<\om}:
 \begin{array}{l}
 \text{some $\tau\preceq\sigma$ is enumerated into $W_e^{A_i}$}\\
 \text{within the first $|\sigma|$ computation steps}
 \end{array}\right\}.
\end{equation}
The finite-time convention makes membership of a given $\sigma$ decidable in $A_i$.

\begin{lemma}\label{lem:rep}
The open set generated by $U_{i,e}$ equals the open set generated by $W_e^{A_i}$.  In particular, $W_e^{A_i}$ dense implies $U_{i,e}$ dense.  Moreover, the $U_{i,e}$ have uniformly computable approximations whose pointwise convergence is bounded by a modulus computable in $A_i$, for each fixed $(i,e)$.
\end{lemma}

\begin{proof}
Every string in $U_{i,e}$ extends a string in $W_e^{A_i}$.  Conversely, if an infinite sequence extends some $\tau\in W_e^{A_i}$, a sufficiently long initial segment has length greater than the stage at which $\tau$ was enumerated, and therefore belongs to $U_{i,e}$.  The same extension argument proves density preservation.

Approximate $U_{i,e}$ by replacing $A_i$ with
$A_{i,t}$ in the time-bounded
test~\eqref{eq:representatives}.
This gives a uniformly computable
$u((i,e),t,\sigma)$.

To obtain an $A_i$-computable convergence modulus
for strings of length at most $L$, simulate the
true first $L$ steps of the $W_e^{A_i}$
enumeration using oracle $A_i$.
Let $q(L)$ be strictly larger than every oracle
query made in those steps (put $q(L)=0$ if there
were no queries).

With $A_i$, determine the finite segment
$A_i\rest q(L)$ and wait for a stage $s_L$ at
which every positive entry of that segment has
appeared in the increasing c.e. approximation
$A_{i,t}$. This search terminates and is
computable in $A_i$.

For every $t\geq s_L$ we have
$A_{i,t}\rest q(L)=A_i\rest q(L)$.
By induction over the first $L$ machine steps,
the computation with $A_{i,t}$ then follows
exactly the true computation: every oracle query
is one of the true queries and receives the same
answer.

Thus all time-bounded tests for $|\sigma|\leq L$
have stabilized. Taking
$m_{i,e}(L)=\max_{\ell\leq L}s_\ell$
gives the required nondecreasing
$A_i$-computable modulus.
\end{proof}

\begin{proof}[Proof of Theorem~\ref{thm:simultaneous}]
Apply Lemma~\ref{lem:local} to the sequence $(U_{i,e})_{i,e}$, enumerated via a fixed computable pairing, with $B_{(i,e)}=A_i$.  Lemma~\ref{lem:rep} verifies its hypotheses.  The resulting total functional $\Psi$ is fixed independently of $A$; put $\Gamma=\Psi$.

Fix a c.e. $A=A_i$ and an $A$-escaping $f$.  For every $e$ for which $W_e^A$ is dense, the corresponding $U_{i,e}$ is dense.  The local lemma yields that $\Gamma^f$ meets $U_{i,e}$, hence also $W_e^A$.  Thus $\Gamma^f$ is weakly $A$-generic.  No assumption was made concerning the oracles attached to any other requirements.
\end{proof}

\section{Consequences and limitations}

Recall that $\I\models\mathsf{DNC}$ means that
$\I$ satisfies the \emph{diagonally noncomputable
principle}: for every $X\in\I$, there is a
diagonally non-$X$-computable function in $\I$.

Corollaries~\ref{cor:ideal} and~\ref{cor:chain} follow from the theorem.  When the c.e. chain in Corollary~\ref{cor:chain} has strictly increasing degrees, its ideal still satisfies the hyperimmune principle $\mathsf{HI}$, independently of lowness: for every $n$ the modulus of the c.e. enumeration of $A_{n+1}$ is computable in $A_{n+1}$ and is not eventually dominated by an $A_n$-computable function.  Otherwise $A_{n+1}$ would be computable from $A_n$.

More generally, any nonprincipal Turing ideal
$\I$ with an internally cofinal family of c.e.
sets satisfies $\mathsf{HI}$.

Indeed, given $X\in\I$, first choose a c.e.
$A\in\I$ with $X\leq_T A$.
Nonprincipality gives $Y\in\I$ with
$Y\not\leq_T A$, and cofinality applied to
$A\oplus Y$ gives a c.e. $C\in\I$ with
$A\oplus Y\leq_T C$.
Thus $X\leq_T A<_T C$, and the enumeration
modulus of $C$ is an $X$-escaping function
in $\I$.

Such an ideal fails $\mathsf{DNC}$: an
incomplete c.e. degree cannot compute an
ordinary diagonally noncomputable function,
by Arslanov's completeness
criterion~\cite{Arslanov}.

Moreover, if $\I$ contained a complete c.e.
degree, then it would contain $\mathbf{0}'$.
Since every c.e. set is computable in
$\mathbf{0}'$, internal c.e. cofinality would
imply that $\I$ is the principal ideal
below $\mathbf{0}'$, contrary to
nonprincipality.

Thus every c.e. set in $\I$ has incomplete
Turing degree. By c.e. cofinality, no
function in $\I$ can compute a diagonally
noncomputable function, already relative
to the computable oracle. Hence these
ideals provide a broad class of examples
in the region
$\mathsf{HI}\wedge\neg\mathsf{DNC}$
considered in~\cite{BGPT}.

The construction can be relativized to an
oracle $Z$. In particular, if $Z\in\I$ and
$\I$ has an internally cofinal family of sets
c.e. relative to $Z$, then every $\I$-escaping
$f$ has a weakly $\I$-generic
$G\leq_T f\oplus Z$.

To see the oracle bookkeeping, an $A_i$ which
is c.e. in $Z$ need not compute $Z$; the
appropriate local oracle is
$B_{(i,e)}=A_i\oplus Z$.
This oracle belongs to $\I$, so $f$ is
$B_{(i,e)}$-escaping, and the $Z$-relative
version of the construction is computable
from $f\oplus Z$.
The conclusion does not assert $G\leq_T f$.

The argument does not characterize all
countable Turing ideals $\I$ for which every
$\I$-escaping function $\I$-computes a
weakly $\I$-generic set, as asked
in~\cite[Question~8.1]{BGPT}.

Its key hypothesis is the availability of a convergence modulus
\emph{in the same oracle that decides each approximated dense set}.
For arbitrary $\Delta^0_2$ oracles, such moduli need not be available locally.

\section*{Acknowledgments}

The main result was discovered by ChatGPT 6 Pro (OpenAI). The proofs were subsequently subjected to separate mathematical audits by Astra 6 Ultra (OpenAI). These audits were textual reviews, not formal verifications. The author takes full responsibility for the mathematical content.

\end{document}